\documentclass[10pt,a4paper,oneside]{article}
\usepackage[T1]{fontenc}
\usepackage{lmodern}
\usepackage{amsmath,mathtools}
\usepackage{xcolor,booktabs}
\IfFileExists{ulem.sty}{\usepackage[normalem]{ulem}}{}
\ifdefined\sout\else
  \newsavebox{\deletedword}
  \newcommand{\strikeone}[1]{%
    \sbox{\deletedword}{#1}%
    \rlap{\rule[.5ex]{\wd\deletedword}{.4pt}}\usebox{\deletedword}\space}
  \NewDocumentCommand{\sout}{>{\SplitList{ }}m}{%
    \leavevmode\ProcessList{#1}{\strikeone}\unskip}
\fi
\usepackage[utf8]{inputenc}
\usepackage[english]{babel}
\usepackage{graphicx}
\usepackage{enumerate}
\usepackage{enumitem}
\usepackage{amsfonts}
\usepackage{amssymb}
\usepackage{amsthm}
\usepackage{wrapfig}
\usepackage{pgfplots}
\pgfplotsset{compat=1.15}
\usepackage{mathrsfs}
\usepackage[hidelinks]{hyperref}
\usetikzlibrary{arrows}
\usepackage{geometry}
\usepackage{tikz}
\usepackage{float}
\usepackage{appendix}
\usepackage{setspace}
\allowdisplaybreaks
\newcommand{\AAo}{\mathring A}
\newcommand{\gradlog}{\nabla\log u}
\newcommand{\lognorm}{|\gradlog|}
\newcommand{\Anorm}{|\AAo|}
\newcommand{\gradAnorm}{\big|\nabla\Anorm\big|}
\newcommand{\inner}[2]{\langle #1,#2\rangle}
\newcommand{\weighted}{\int_\Omega u\eta^4}
\newcommand{\energy}{\mathcal E}
\newcommand{\remainder}{\mathcal R}
\newcommand{\errorbound}{\varepsilon\energy+C_\varepsilon\remainder}
\DeclareMathOperator{\diver}{div}
\DeclareMathOperator{\Ric}{Ric}
\newcommand{\RicO}{{\Ric}^{\circ}}
\DeclareMathOperator{\tr}{tr}

\newtheorem{teorema}{Theorem}[section]

\newtheorem{lemma}[teorema]{Lemma}

\theoremstyle{definition}

\begin{document}
\title{Do Carmo's question in dimensions up to 11}
\date{}
\author{Barbara Nelli, Claudia Pontuale}

\maketitle

\begin{abstract}
    We prove that every complete noncompact hypersurface
immersed in $\mathbb{R}^{n+1}$, $2\leq n\leq 11$,
with constant mean curvature and finite Morse index
is minimal.
The result is new in dimensions $7\leq n\leq 11$
and gives an affirmative answer to a question posed
by M.~P.~do Carmo in 1989.
\end{abstract}

\noindent {\bf MSC 2020 subject classification:}  {53A10, 53C42.}

\noindent{{\bf Keywords:} constant mean curvature, stability, finite index.}

\section*{Introduction}
The classical do Carmo's question \cite{docarmo} asks whether a complete, noncompact, stable, constant mean curvature (CMC) hypersurface immersed in the Euclidean Space must necessarily be minimal $(H=0)$. 

The question was motivated by the fact that this is always true for a graphical hypersurface, by a simple application of the maximum principle (see \cite{nellisurvey}).
Moreover, for the case of surfaces, this question was already known to be affirmative(\cite{silveira}, \cite{lopezros}). Later on, the question was proved true in $n=3,4$ by  Cheng \cite{cheng} and independently by  Elbert, the first author and  Rosenberg \cite{elbertnelliros} using the so called \textit{conformal method}. 

Then, for nearly two decades, do Carmo's question remained
open in higher dimensions without additional assumptions.
Only very recently  the cases $n=5$ and $n=6$
have been settled in rapid succession.
In dimension $n=5$, Chen-Hong-Li \cite{chenhongli} answered affirmatively to the question using a $\mu$-\textit{bubble method}, in the spirit of \cite{chodoshli} and \cite{mazet} (see also \cite{miranda}). Finally, a positive answer in $n=6$ was given by Wang \cite{wang} using a \textit{Green's function method}.

Positive answers were also obtained under additional global assumptions.
Alencar-do Carmo \cite{AdC} settled the question under \textit{polynomial
volume growth}, and Ilias, the first author and Soret
\cite{entropies} extended their result to the case of \textit{subexponential
volume growth}.
Under a suitable lower bound on the Ricci curvature, the authors
\cite{nellipont} proved minimality in all dimensions, while in low
dimensions the same conclusion was obtained in \cite{entropies}
assuming that the \textit{total curvature entropy} vanishes.
The latter result relies on Caccioppoli-type inequalities for stable
CMC hypersurfaces \cite{caccioppoli}, which also play a central role
in the present paper.
Finally, Ilias, the first author and Soret \cite{entropies} settled
the question for properly embedded hypersurfaces with bounded second
fundamental form. In a recent preprint, Niu \cite{niu} removed
this boundedness assumption, thus settling the question for all
properly embedded hypersurfaces.

 It is worth emphasizing that do Carmo's question is the CMC counterpart of the stable Bernstein problem,
which asks whether every complete two-sided stable minimal hypersurface of
$\mathbb{R}^{n+1}$ is a hyperplane. For $n=2$ this is the theorem of do
Carmo-Peng \cite{docarmopeng}, 
Fischer-Colbrie-Schoen \cite{fischercolbrieschoen} and
Pogorelov \cite{pogorelov}. Schoen-Simon-Yau \cite{schoensimonyau} settled
$n\le5$ under a Euclidean volume growth assumption, and the full problem was
solved for $n=3$ by Chodosh-Li \cite{chodoshli} (see also
\cite{cmr}, \cite{ccmmr} and \cite{lynch}), for $n=4$ by
Chodosh-Li-Minter-Stryker \cite{clms}, for $n=5$ by
Mazet \cite{mazet}, and for $n=6$ by Hong, Li and Wang \cite{hongliwang}.
For $n\ge7$ the answer is negative: the area-minimizing cones of Simons type
\cite{simon, bdgg} are smoothed out by complete, stable, non-flat minimal
hypersurfaces \cite{HS85}.

\

The connection between the two problems is particularly
striking in dimensions five and six. Indeed, despite
the different methods employed, the proofs of
\cite{chenhongli} in dimension five and
\cite{wang} in dimension six both rely on the stable
Bernstein theorem in the corresponding dimension
to obtain curvature estimates by a blow-up argument.
This approach encounters a natural obstruction in
dimension seven, due to the existence of complete,
stable, non-flat minimal hypersurfaces.

We believe, however, that do Carmo's question has an
affirmative answer in every dimension.
In this paper, we develop an approach independent of
the stable Bernstein theorem, which allows us to answer
do Carmo's question affirmatively up to dimension eleven,
under the weaker assumption of finite Morse index.
More precisely, we prove the following theorem.

\begingroup
\renewcommand{\theteorema}{A}
\begin{teorema}
\label{thm:main}
    Let $M$ be a complete, noncompact, finite index, constant mean curvature hypersurface immersed in $\mathbb R^{n+1}$, $2 \le n \le 11$. Then $M$ is minimal $(H=0)$.
\end{teorema}
\endgroup

A common thread in the various approaches to do Carmo's question is the
introduction of a suitable weight, either as a conformal factor
\cite{cheng, elbertnelliros}, in the variational problem defining the
$\mu$-bubbles \cite{chenhongli}, through the Green function of the Laplacian
\cite{wang}, or through the inverse of the radius of the largest tangent ball
on the mean convex side \cite{niu}. The main novelty of our approach is the
introduction of a suitably chosen weight in the Caccioppoli inequality, which
allows us to dispense entirely with any assumption on the volume growth of
the hypersurface.

More precisely, we first establish a weighted Caccioppoli inequality
on a stable open subset of $M$, where the weight is a positive solution
of $\Delta u=\lambda u$. The proof relies on a suitable choice of the
test function in the stability inequality, combined with integral
estimates derived from Bochner's formula, Simons' formula and the
contracted Bianchi identity. The restriction on the dimension arises
in the proof of this inequality.

Since $M$ has finite index, it is stable outside a compact set $K$ (see the begin of Section \ref{caccio-section} for a discussion about the notions of stability).
In order to apply the weighted Caccioppoli inequality on $M\setminus K$,
we need two cut-off functions, an inner one vanishing in a neighborhood
of $K$ and an outer one ensuring compact support.

The key point is then to choose a weight which allows us to control
the contributions of both cut-off functions. To this end, by means of
the resolvent of the Laplacian, we construct a family of positive
weights $u_\lambda$ for which we prove that
\[
 \int_M u_\lambda=1
 \qquad\text{and}\qquad
 \lim_{\lambda\to0}\int_{K_0}u_\lambda=0
\]
for every compact subset $K_0\subset M$.

The first property allows us to control the contribution of the outer
cut-off, independently of the volume growth of $M$, while the second
one allows us to control the contribution of the inner cut-off.
Letting first the radius of the outer cut-off tend to infinity and
then $\lambda$ tend to zero, we conclude that $H=0$.

\

The paper is organized as follows. In Section 1 we state  and prove the resolvant estimate and state the Caccioppoli inequality. Section 2 and Section 3 contain the proof of the Caccioppoli inequality  and of Theorem 
\ref{thm:main}, respectively. The Appendix contains the proof the integral inequalities of Lemma 2.1 and of the inequality \eqref{eq:fourth}.

\section{A Caccioppoli inequality}\label{caccio-section}

Throughout this paper \(M\) will be  a two sided hypersurface of constant mean curvature  \(H=\tr A/n\), \(n\ge2\), in \(\mathbb R^{n+1}\),  $A$ beeing the shape operator on $M$. Let \(g\) be the induced metric and set   \(\AAo=A-HI\).
 Recall that an open subset $\Omega\subset M$ is \emph{stable} if
\begin{equation}
\label{eq:stability}
    \int_\Omega |A|^2\varphi^2
    \leq\int_\Omega|\nabla\varphi|^2,
    \qquad \forall\varphi\in C_c^\infty(\Omega).
\end{equation}
By a standard density argument, \eqref{eq:stability} also holds
for every Lipschitz function $\varphi$ with compact support
in $\Omega$.

The {\em Morse index} of $M$ is the maximal dimension of a vector
subspace of $C_c^\infty(M)$ on which the quadratic form
\[
    Q(\varphi,\varphi)
    =\int_M\left(|\nabla\varphi|^2-|A|^2\varphi^2\right)
\]
is negative definite. It is well known that a hypersurface
of finite Morse index is stable outside a compact set.

It is well known that a complete noncompact CMC
hypersurface has finite Morse index if and only if
it is stable outside a compact set
(see \cite[Proposition~2.1]{caccioppoli}).

Recall that $M$ is said to be \emph{weakly stable}
if \eqref{eq:stability} holds for every
$\varphi\in C_c^\infty(M)$ satisfying
\(\int_M\varphi=0.\)
Clearly, stability implies weak stability.

Moreover, since the space of compactly supported
smooth functions with zero integral has codimension
one in $C_c^\infty(M)$, a weakly stable hypersurface
has Morse index at most one
(see also \cite[p.~3]{miranda}).
In particular, Theorem~\ref{thm:main} applies
to weakly stable CMC hypersurfaces.

\subsection{The Resolvent Estimate}

In this subsection, we use the resolvent of the Laplacian
to construct a family of positive functions $u_\lambda$,
$\lambda>0$, which will serve as weights in the
Caccioppoli inequality \eqref{eq:local}.

\begin{teorema}[Resolvent estimate]
\label{thm:resolvent}
Let $(M,g)$ be a complete, connected, noncompact Riemannian
manifold without boundary and with infinite volume.
Let $\psi\in C_c^\infty(M)$ be a nonnegative function satisfying
\[
\int_M\psi=1.
\]
Then, for every $\lambda>0$, there exists a minimal positive
solution $u_\lambda\in C^\infty(M)$ of
\begin{equation}
\label{eq:risolvente}
-\Delta u_\lambda+\lambda u_\lambda=\lambda\psi
\qquad\text{on }M.
\end{equation}
Moreover, the following estimates hold:
\begin{equation}
\label{eq:constrainu}
\int_M u_\lambda\leq 1,\qquad
\|u_\lambda\|_{2}\leq\|\psi\|_{2},\qquad
\|\nabla u_\lambda\|_{2}^2
\leq  \lambda\|\psi\|_2^2.
\end{equation}
Furthermore, for every compact subset $K\subset M$,
\begin{equation}
\label{eq:localconvergence}
\lim_{\lambda\to 0}\int_K u_\lambda=0.
\end{equation}
\end{teorema}

\begin{proof}
    Let $\{D_j\}_j$ be an exaustion of $M$ by compact connected domains with smooth boundary. Assume that $\operatorname{supp}(\psi) \subset D_1$ and $\bar D_j \subset D_{j+1}$.

    Consider the following problem on $D_j$
    \[
\begin{cases}
-\Delta u_j+\lambda u_j=\lambda\psi &\text{in }D_j,\\
u_j=0 &\text{on }\partial D_j,
\end{cases}
\]
for fixed $\lambda$. A weak solution to this problem exists since the operator $-\Delta + \lambda$ since the
associated bilinear form is continuous and coercive on
$H_0^1(D_j)$. Standard elliptic regularity gives a smooth solution $u_j$.
Moreover,
\begin{equation}
    0 \le u_j \le ||\psi||_\infty  \quad \text{and } u_j \le u_{j+1}.
\end{equation}
Integrating the equation for $u_j$ and rearranging terms
\begin{equation}
     \int_{D_j} u_j = 1+ \frac{1}{\lambda} \int_ {\partial D_j} 
 \partial_n u_j <1 
 \end{equation}
   where the last inequality comes from the Hopf maximum principle. 

   Multiplying the equation by $u_j$ and integrating over $D_j$, using that $u=0$ on the boundary,
   \begin{equation}
      \int_{D_j}|\nabla u_j|^2 + \lambda \int_{D_j} u_j^2 \le \lambda ||\psi||_2 ||u_j||_2 
   \end{equation}
   where the last inequality is H\"older inequality.
   Thus,
   \begin{equation}
   \label{eq:stimeuj}
       ||u_j||_2 \le ||\psi||_2, \quad ||\nabla u_j||^2 \le \lambda ||\psi||_2^2 .
   \end{equation}
   Passing to the limit, since the sequence of $u_j$ is monotone and bounded, we obtain
   \begin{equation}
       u_\lambda (x)= \lim_{j \to \infty} u_j (x).
   \end{equation}
   Schauder estimates together with Arzelà-Ascoli and a diagonal argument allow us to pass to the limit in the equation and obtain a solution $u_\lambda$ of $- \Delta u_\lambda + \lambda u_\lambda = \lambda \psi$.

The estimates in \eqref{eq:constrainu} are obtained by passing to the limit in \eqref{eq:stimeuj} and applying monotone convergence and Fatou's lemma.

Finally, let us prove \eqref{eq:localconvergence}. 
By \eqref{eq:constrainu}, we have for a sequence $\lambda_j \to 0$,
\[
    \|u_{\lambda_j}\|_{H^1(M)}^2
    \leq (1+\lambda_j)\|\psi\|_2^2.
\]
Hence, up to a subsequence,
\[
    u_{\lambda_j}\rightharpoonup u
    \qquad\text{weakly in } H^1(M).
\]
Moreover, by the Rellich--Kondrachov compactness theorem
and a diagonal argument, we may assume that
\[
    u_{\lambda_j}\longrightarrow u
    \qquad\text{strongly in } L^2_{\mathrm{loc}}(M).
\]
On the other hand, by \eqref{eq:constrainu},
\[
    \|\nabla u_{\lambda_j}\|_2
    \leq \sqrt \lambda_j\|\psi\|_2
    \longrightarrow 0.
\]
It follows that $\nabla u=0$ almost everywhere on $M$.
Since $M$ is connected, $u$ is constant. Furthermore,
as $u\in L^2(M)$ and $\operatorname{Vol}(M)=\infty$,
we necessarily have $u\equiv0$.

Since every sequence $\lambda_j\to 0$ admits a
subsequence converging to zero in $L^2_{\mathrm{loc}}(M)$,
we conclude that
\[
    u_\lambda\longrightarrow0
    \qquad\text{in } L^2_{\mathrm{loc}}(M)
    \quad\text{as }\lambda\to 0.
\]
Finally, the Cauchy--Schwarz inequality yields
\[
    \int_K u_\lambda
    \leq \operatorname{Vol}(K)^{1/2}
    \|u_\lambda\|_{L^2(K)}
    \longrightarrow0.
\]
\end{proof}

\subsection{The Weighted Caccioppoli inequality }

A key ingredient in the proof of Theorem~\ref{thm:main}
is the following local weighted Caccioppoli inequality,
which holds on any stable open subset of $M$.

\begin{teorema}
\label{thm:disuguaglianza_fondamentale}
    Assume $2\le n\le 11$. Let $H>0$ be the mean curvature of $M$ and let $\Omega $ be a stable open set of $M$. Let $u\in C^\infty(\Omega)$, $u>0$, with $\Delta u=\lambda u$ for some
$\lambda\ge 0$, where $\Delta=\operatorname{div}\nabla$.\\Then,
\begin{equation}\label{eq:local}
  \int_\Omega u\,\eta^4\bigl(|\nabla\log u|^4+|\AAo|^4+H^4\bigr)
  \;\le\; C_n\int_\Omega u\bigl(|\nabla\eta|^4+\lambda^2\eta^4\bigr)
\end{equation}
for every Lipschitz $\eta\ge 0$ with compact support in $\Omega$.
\end{teorema}

The proof of the weighted Caccioppoli inequality
constitutes the most technically demanding part of
the paper. We devote the next section to its proof.

\section{Proof of  the weighted Caccioppoli inequality}\label{sec:fundamental}

\begingroup
\setlength{\abovedisplayskip}{10pt plus 2pt minus 2pt}
\setlength{\belowdisplayskip}{10pt plus 2pt minus 2pt}
\setlength{\jot}{6pt}

Let \(u>0\) satisfy
\(\Delta u=\lambda u\) in an open set \(\Omega\subset M\), with \(\lambda\ge0\).
Fix a nonnegative Lipschitz function \(\eta\) with compact support in \

Set \(e=\gradlog/\lognorm\) where \(\gradlog\ne0\) and let \(P_e\) be the orthogonal projection onto
the line spanned by \(e\), given by
\[
 P_e(X)=\inner{X}{e}\,e,\qquad X\in T_xM.
\]

 $X\in T_xM$  is a measurable
unit vector.
Then \(I-P_e\) is the orthogonal projection onto \(e^\perp\). In particular,
\(\tr(I-P_e)=n-1\) and \((I-P_e)e=0\). 

We seek a symmetric endomorphism $D$ such that
\[
\operatorname{tr}D=0
\qquad\text{and}\qquad
De=-(\nabla^2\log u)e.
\]
Since $(I-P_e)e=0$, the second condition is satisfied
by subtracting any multiple of $I-P_e$ from
$-\nabla^2\log u$.
To satisfy the first condition as well, recalling that
$\operatorname{tr}(I-P_e)=n-1$ and
$\Delta\log u=\lambda-|\nabla\log u|^2$, we set
\begin{equation}\label{eq:D}
D=-\nabla^2\log u
-\frac{|\nabla\log u|^2-\lambda}{n-1}(I-P_e).
\end{equation}

 In order to prove the Caccioppoli inequality \eqref{eq:local},
we shall need to estimate terms of the form
\[
 u\eta^3|\nabla\eta|
 \big(\lognorm|D|+\Anorm|\nabla\AAo|\big),\qquad
 u\eta^2|\nabla\eta|^2\Anorm^2,\qquad
 \lambda u\eta^4\Anorm^2.
\]
Our aim is to estimate these terms in such a way that,
after integration and absorption, only the integrals of
\(u|\nabla\eta|^4\) and \(\lambda^2u\eta^4\)
remain on the right hand side. To this end, we set
\[
 Z=\lognorm^2+\Anorm^2+H^2+|D|+|\nabla\AAo|+\lambda
\]
and define
\begin{equation}\label{eq:energy}
 \energy=\weighted Z^2,\qquad
 \remainder=\int_\Omega u\big(|\nabla\eta|^4+
 \lambda^2\eta^4\big).
\end{equation}

With these definitions, the proof of
Theorem~\ref{thm:disuguaglianza_fondamentale} reduces to
showing that
\begin{equation}
\label{eq:energyestimate}
   \int_\Omega u\,\eta^4\bigl(|\nabla\log u|^4+|\AAo|^4+H^4\bigr)\leq C_n\mathcal R,
\end{equation}
We remark that throughout the proof, we may allow an additional
term of the form $\varepsilon\mathcal E$ on the right hand
side of \eqref{eq:energyestimate}, since it can be absorbed
into the left hand side by choosing $\varepsilon>0$
sufficiently small.
Indeed, the Gauss equation together with estimates \eqref{eq:bochner} and \eqref{eq:simons}
below, taking $p\equiv 1$ in the latter, implies that
$\mathcal E$ is bounded by a dimensional constant times the sum
of $\mathcal R$ and the left-hand side of 
\eqref{eq:energyestimate}.

It therefore suffices to prove that, for every \(\varepsilon>0\),
\begin{equation}
    \label{eq:energyestimate2}
    \mathcal \int_\Omega u\,\eta^4\bigl(|\nabla\log u|^4+|\AAo|^4+H^4\bigr)\leq\varepsilon\mathcal E+C_\varepsilon\mathcal R,
\end{equation}
where \(C_\varepsilon\) depends only on \(n\) and \(\varepsilon\).

We call an integral an \emph{error term} if its absolute value is bounded by
\(\errorbound\) for every \(\varepsilon>0\), uniformly in \(u,\eta,H,\lambda\).
We can thus make the coefficient of \(\energy\) as small as needed, even
after adding a fixed number of such terms.

The proof of \eqref{eq:energyestimate2} relies on combining
the stability inequality with suitable integral versions of
standard geometric identities. We collect these estimates
in Lemma~\ref{lem:four} and, for the sake of readability,
postpone its proof to the Appendix.

\begin{lemma}[Fundamental integral estimates]\label{lem:four}
For every \(\varepsilon>0\) the following inequalities hold.
\begin{alignat}{2}
 &\textnormal{(Bochner)}\quad
 &\left|\weighted\left(|D|^2+\frac{\lognorm^4}{n-1}
       +\lognorm^2\Ric(e,e)\right)\right|
 &\le\errorbound,\label{eq:bochner}\\
 &\textnormal{(Bianchi)}\quad
 &\left|\weighted\left(\inner{\RicO}{D}
       -\frac n{n-1}\lognorm^2 \RicO(e,e)\right)\right|
 &\le\errorbound,\label{eq:bianchi}\\
 &\textnormal{(Hessian)}\quad
 &\left|\weighted\lognorm^2 D(e,e)\right|
 &\le\errorbound.\label{eq:direction}
\intertext{If \(p=p(\Anorm)\) is \(C^1\) as a function of \(\Anorm^2\) and both
\(p\) and \(\Anorm p'\) are bounded, then}
 &\textnormal{(Simons)}\quad
 &\left|\weighted\left\{
 \begin{aligned}
  &p|\nabla\AAo|^2+\Anorm p'\gradAnorm^2\\
  &-p\big(\Anorm^4-nH^2\Anorm^2-nH\tr(\AAo^3)\big)
 \end{aligned}
 \right\}\right|
 &\le\errorbound .\label{eq:simons}
 \end{alignat}
Here $\RicO$ is the traceless part of the Ricci tensor and \(p'\) is the derivative with respect to \(\Anorm\). The constants depend only on \(n,\varepsilon\)
and, in \eqref{eq:simons}, on \(\|p\|_\infty\).
\end{lemma}
\par\endgroup

\

We conclude this section by establishing three
preliminary estimates that will be used in its proof.
Estimates \eqref{eq:young} and \eqref{eq:drift}
will also be used in Section~\ref{sec:test}
when applying the stability inequality.

\

By the definition of \(Z\), we have
\(\lognorm|D|+\Anorm|\nabla\AAo|\le 2Z^{3/2}\) and \(\Anorm^2\le Z\).
Thus the three types of terms involving \(\nabla\eta\) or \(\lambda\)
are controlled by the following estimate, valid for every \(\varepsilon>0\).
\begin{equation}\label{eq:young}
 \int_\Omega u\big(\eta^3|\nabla\eta|Z^{3/2}
      +\eta^2|\nabla\eta|^2 Z+\lambda\eta^4 Z\big)\le\errorbound .
\end{equation}
Indeed, we apply Young's inequality to
\[
 (\eta\sqrt Z)^3|\nabla\eta|,\qquad
 (\eta^2 Z)|\nabla\eta|^2,\qquad
 (\eta^2 Z)(\lambda\eta^2),
\]
with exponents \(4/3\) and \(4\) for the first product and \(2\) and \(2\)
for the other two. Choosing the coefficient of \(\eta^4Z^2\) to be
\(\varepsilon/3\) in each case, we obtain \eqref{eq:young} after
multiplying by \(u\) and integrating over \(\Omega\).

We record two consequences of \eqref{eq:young}. First, if \(Y\) is a
locally Lipschitz vector field with \(|Y|\le CZ^{3/2}\), integration by
parts gives
\begin{equation}\label{eq:div}
 \left|\int_\Omega\eta^4\diver(uY)\right|
 =4\left|\int_\Omega u\eta^3\inner{Y}{\nabla\eta}\right|
 \le\errorbound .
\end{equation}
For the last inequality we use \(|Y|\le CZ^{3/2}\) and apply
\eqref{eq:young} with \(\varepsilon/(4C)\) in place of \(\varepsilon\).

Second, if \(G\) is a locally Lipschitz function with \(|G|\le CZ\), then
\begin{equation}\label{eq:drift}
 \left|\weighted\inner{\gradlog}{\nabla G}\right|\le\errorbound .
\end{equation}
In fact, using \(u\gradlog=\nabla u\) and the compact support of \(\eta\),
\[
 \weighted\inner{\gradlog}{\nabla G}
 =-\lambda\weighted G
  -4\int_\Omega u\eta^3G\inner{\gradlog}{\nabla\eta}.
\]
Since \(\lambda|G|\le C\lambda Z\) and
\(|G|\lognorm\le CZ^{3/2}\), the two terms on the right are controlled
by \eqref{eq:young}. In particular, \eqref{eq:drift} requires no estimate
on \(\nabla G\).

\subsection{The test function and the Simons estimate}\label{sec:test}

 In this subsection, we choose a suitable test function for the stability inequality  in order to obtain the fourth powers of $|\nabla\log u|$,
$|\mathring{A}|$ and $H$ appearing in \eqref{eq:local}.

Moreover, as differentiating the test function introduces terms involving
both the Hessian of $\log u$ and the derivatives of
$|\mathring{A}|$, we estimate the latter
by combining Simons' estimate with the refined Kato inequality. The Hessian term will be estimaded in subsection \ref{sec:hessian}.

For the rest of the proof, we write
\[
 r=\Anorm,\qquad h=\sqrt{n(n-1)}\,H.
\]
With this normalization, the Gauss equation gives
\[
 \operatorname{Scal}=h^2-r^2,\qquad
 |A|^2=r^2+\frac{h^2}{n-1},
\]
where \(\operatorname{Scal}\) denotes the scalar curvature of \(M\)
with respect to the induced metric.

We take
\begin{equation}\label{eq:test}
 \varphi=\eta^2\sqrt u\,z,\qquad
 z=\sqrt{\lognorm^2+F^2},\qquad
 F(r)=\sqrt c\left(\sqrt{r^2+\frac{h^2}4}+\frac h3\right),
\end{equation}
where \(c=14/5\). Here \(F'\) denotes the derivative of \(F\) with
respect to \(r\), keeping \(h\) fixed.
Notice that
\[
cr^2 \le F^2 \le c_n (r^2 + H^2), \quad 0\le rF'\le F, \quad |F'|\le\sqrt c.
\]

Note that $\varphi$ is Lipschitz and compactly supported in
$\Omega$, it is an admissible test function in the stability
inequality.

Integrating the
cross term \(\frac12\inner{\nabla u}{\nabla(\eta^4z^2)}\) by parts gives
\[
 \int_\Omega|\nabla\varphi|^2
 =\int_\Omega u|\nabla(\eta^2z)|^2
 +\frac14\weighted\lognorm^2 z^2
 -\frac{\lambda}{2}\weighted z^2 .
\]
We discard the last term since \(\lambda\ge0\). The two terms in the expansion
of \(u|\nabla(\eta^2z)|^2\) containing \(\nabla\eta\) are
\[
 4u\eta^2z^2|\nabla\eta|^2,\qquad
 4u\eta^3z\inner{\nabla\eta}{\nabla z}.
\]
Their integrals are error terms by \eqref{eq:young},
since \(z^2\le CZ\) and
\(|\nabla z|\le |De|+|F'|\gradAnorm\le CZ\). 
Then,  in the expansion
of \(u|\nabla(\eta^2z)|^2\), we only  need to consider the term containg $|\nabla z|$.
Thus stability gives
\begin{equation}\label{eq:stability-z}
 \weighted\left\{
 \left(|A|^2-\frac{\lognorm^2}4\right)(\lognorm^2+F^2)
 -|\nabla z|^2\right\}\le\errorbound .
\end{equation}
We now estimate \(|\nabla z|^2\) more carefully. We shall need a multiple
of \(\Anorm^2D(e,e)\) when we complete the square in the Hessian in \eqref{eq:compl_square}.
For this reason we add and subtract \(\ell\Anorm^2\gradlog/2\) in
\(z\nabla z\), with \(\ell\) to be chosen in Section~\ref{sec:hessian}.
By \eqref{eq:D},
\begin{equation}\label{eq:split}
 z\nabla z
 =-\lognorm\left(De-\frac{\ell\Anorm^2}{2}e\right)
 +F\left(F'\nabla\Anorm-\frac{\ell\Anorm^2}{2F}\gradlog\right).
\end{equation}
Since \(z^2=\lognorm^2+F^2\), applying the Cauchy--Schwarz inequality
\[
|aX+bY|^2\leq (a^2+b^2)(|X|^2+|Y|^2)
\]
to \eqref{eq:split}, with $a=-|\nabla\log u|$, $b=F$ and $X,Y$ the
two vectors in parentheses, and observing that
$a^2+b^2=z^2$, we obtain, after dividing by $z^2$,
\[
|\nabla z|^2
\leq
\left|De-\frac{\ell|\mathring{A}|^2}{2}e\right|^2
+
\left|F'\nabla|\mathring{A}|
-\frac{\ell|\mathring{A}|^2}{2F}\nabla\log u\right|^2.
\]

By the chain rule, the cross term in the second square
can be written as
\[
-\ell\left\langle\nabla\log u,
\nabla\left(\int_0^{|\mathring{A}|}
y^2\frac{F'(y)}{F(y)}\,dy\right)\right\rangle.
\]

Since $0\leq yF'(y)\leq F(y)$, we have
\[
0\leq\int_0^{|\mathring{A}|}
y^2\frac{F'(y)}{F(y)}\,dy
\leq\frac{|\mathring{A}|^2}{2}\leq\frac Z2.
\]
Hence, by \eqref{eq:drift}, the integral of the cross term with
weight $u\eta^4$ is an error term.

Using also
\(\Anorm^4/F^2\le\Anorm^2/c\), we find
\begin{equation}\label{eq:cost}
\begin{aligned}
 \weighted|\nabla z|^2
 &\le\weighted\left\{
 \left|De-\frac{\ell\Anorm^2}2e\right|^2
 +(F')^2\gradAnorm^2
 +\frac{\ell^2}{4c}\lognorm^2\Anorm^2\right\}\\
 &\quad+\errorbound .
\end{aligned}
\end{equation}

The term involving \(\nabla\Anorm\) determines the condition we impose on
the multiplier in \eqref{eq:simons}. Take \(p\ge0\) as in Lemma~\ref{lem:four} (recall that $F'$ is bounded)
and require
\begin{equation}\label{eq:pcondition}
 \frac{n+2}{n}p+\Anorm p'\ge(F')^2 .
\end{equation}
The refined Kato inequality for CMC hypersurfaces in Euclidean space \cite[Lemma 3.1]{caccioppoli} gives
\[
 p|\nabla\AAo|^2+\Anorm p'\gradAnorm^2
 \ge\left(\frac{n+2}{n}p+\Anorm p'\right)\gradAnorm^2
 \ge(F')^2\gradAnorm^2 .
\]
These inequalities hold almost everywhere, since the weak gradient of
\(\Anorm\) vanishes almost everywhere on its zero set.

We use \eqref{eq:cost} in \eqref{eq:stability-z} and add the integral in
the Simons estimate \eqref{eq:simons} to the left hand side. By the preceding inequality, the
terms containing derivatives of \(\AAo\) have a nonnegative sum. Dropping
them yields
\begin{equation}\label{eq:afterSimons}
\begin{aligned}
 \weighted\Bigg\{&
 \left(|A|^2-\frac{\lognorm^2}4\right)(\lognorm^2+F^2)
 -p\big(\Anorm^4-nH^2\Anorm^2-nH\tr(\AAo^3)\big)\\
 &-\left|De-\frac{\ell\Anorm^2}2e\right|^2
 -\frac{\ell^2}{4c}\lognorm^2\Anorm^2
 \Bigg\}\le\errorbound .
\end{aligned}
\end{equation}

\subsection{The term involving the Hessian by the Bochner formula}\label{sec:hessian}
\par\smallskip

We now turn to the terms involving the Hessian of $\log u$.
The key observation is that Bochner's formula provides a
positive multiple of $|D|^2$. Combining this term with the
integral estimates of Section~3 allows us to complete the
square in $D$ and obtain, up to error terms, a lower bound
independent of both $D$ and the direction $e$.

We add \(a=72/25\) times the integral in the Bochner estimate
\eqref{eq:bochner} to \eqref{eq:afterSimons}.  Recalling that by Gauss equation,
\[
 a\lognorm^2\Ric(e,e)
 =\frac an(h^2-r^2)\lognorm^2+a\lognorm^2\RicO(e,e)
\]
and collecting like terms, we obtain
\begin{equation}\label{eq:before_hessian}
\begin{aligned}
&\int_\Omega u\eta^4\Bigg\{
\left(\frac{a}{n-1}-\frac14\right)|\nabla\log u|^4\\
&\qquad+\left(|A|^2-\frac{F^2}{4}
+\frac{a}{n}(h^2-r^2)-\frac{\ell^2r^2}{4c}\right)
|\nabla\log u|^2\\
&\qquad+|A|^2F^2
-p\left(r^4-nH^2r^2-nH\operatorname{tr}(\mathring{A}^3)\right)\\
&\qquad+a|D|^2
+a|\nabla\log u|^2\operatorname{Ric}^{\circ}(e,e)
-\left|De-\frac{\ell r^2}{2}e\right|^2
\Bigg\}\\
&\qquad\leq\varepsilon\mathcal E+C_\varepsilon\mathcal R.
\end{aligned}
\end{equation}

Collecting all the terms involving $D$ or the direction $e$,
we obtain
\[
a|D|^2
+a|\nabla\log u|^2\operatorname{Ric}^{\circ}(e,e)
-\left|De-\frac{\ell|\mathring{A}|^2}{2}e\right|^2.
\]
Our aim is to bound this expression from below, up to
error terms after integration, in terms of
$|\nabla\log u|$, $|\mathring{A}|$ and $H$ only.
To this end, we use the Bianchi estimate \eqref{eq:bianchi} together
with \eqref{eq:direction} to complete the square in $D$.

Since \(P_e\) is an orthogonal projection of rank one, the squared norm
of its traceless part depends only on \(n\). We set
\begin{equation}\label{eq:kdeltarho}
 k=\left|P_e-\frac{I}{n}\right|^2=\frac{n-1}{n},\qquad
 \delta=\frac1{10},\qquad
 \rho=\left(\frac1k+\delta\right)^{-1}.
\end{equation}

We add the integrals in \eqref{eq:bianchi} and \eqref{eq:direction}
multiplied by \(a\rho\) and \(2\delta(a-k)\), respectively.
Lemma~\ref{lem:four} allows us to do this without
changing the form of the right hand side. To see the effect of this choice, put
\[
 W=D+\delta\lognorm^2\left(P_e-\frac{I}{n}\right)+\frac\rho2\RicO,\qquad
 Y=\frac12\big(\rho \RicO+\ell\Anorm^2 I\big)e .
\]
Since \(\tr P_e=1\) and \(P_e e=e\), we have \(\tr W=0\) and
\(We-Y=De-\ell\Anorm^2e/2+k\delta\lognorm^2e\).

The left hand side of the following identity collects
all the terms involving $D$ or the direction $e$ that
remain to be estimated after adding the above integrals
and omitting the common factor $u\eta^4$.
Completing the square in $D$, we obtain
\begin{equation}\label{eq:Hessian}
\begin{aligned}
 &a|D|^2+a\lognorm^2\RicO(e,e)-\left|De-\frac{\ell\Anorm^2}2e\right|^2\\
 &\quad+a\rho\left(\inner{\RicO}{D}-\frac{\lognorm^2}{k}\RicO(e,e)\right)
       +2\delta(a-k)\lognorm^2D(e,e)\\
 &=a|W|^2-|We-Y|^2-\frac{a\rho^2}4|\RicO|^2\\
 &\quad-k(a-k)\delta^2\lognorm^4-k\delta\ell\lognorm^2\Anorm^2 .
\end{aligned}
\end{equation}

Indeed, for every traceless symmetric endomorphism \(T\),
\(\inner{T}{P_e-I/n}=\inner{T}{P_e}=T(e,e)\).
Expanding the two squares on the right hand side of \eqref{eq:Hessian},
we use this identity for \(T=D\) and \(T=\RicO\), together with
\eqref{eq:kdeltarho}.

Collecting   terms gives the left hand side of \eqref{eq:Hessian}. We now estimate the right hand side of \eqref{eq:Hessian} from below.
We first estimate the terms involving $W$, in order to
eliminate the dependence on $D$.

 The square of each eigenvalue of a  traceless symmetric endomorphism is at
most \(k\) times the sum of their squares (Cauchy's inequality applied
to the sum of the other eigenvalues).
Hence \(|We|\le\sqrt k\,|W|\).
Since $a>k$, completing the square in $|W|$ gives
\begin{equation}\label{eq:compl_square}
\begin{aligned}
a|W|^2-|We-Y|^2
&\geq a|W|^2-(\sqrt{k}|W|+|Y|)^2\\
&=(a-k)\left(|W|-\frac{\sqrt{k}}{a-k}|Y|\right)^2
-\frac{a}{a-k}|Y|^2\\
&\geq-\frac{a}{a-k}|Y|^2.
\end{aligned}
\end{equation}

It remains to estimate $|Y|^2$ and
$|\operatorname{Ric}^{\circ}|^2$ in terms of
$|\mathring{A}|$ and $H$.

We can now choose $\ell$ in order to obtain a suitable
upper bound for $|Y|$, independent of the direction $e$.
By Gauss equation and the definition of $Y$, we have
\[
Y=\frac{\rho}{2}\left\{
(n-2)H\mathring{A}
-\left(\mathring{A}^2-
\left(\frac1n+\frac{\ell}{\rho}\right)
|\mathring{A}|^2 I\right)
\right\}e.
\]
Thus, the freedom in the choice of $\ell$ allows us to
translate all the eigenvalues of $\mathring{A}^2$ by the
same amount.
Since $\mathring{A}$ is a traceless symmetric endomorphism,
the eigenvalues of $\mathring{A}^2$ belong to the interval
$[0,k|\mathring{A}|^2]$. We wish to choose the translation
which gives the smallest possible uniform bound for their
absolute values, based on this information.
To this end, observe that, for every $L>0$ and $t\in\mathbb R$,
\[
\max_{x\in[0,L]}|x-t|
=\max\{|t|,|L-t|\}\geq\frac L2,
\]
with equality if and only if $t=L/2$.
Hence, subtracting the midpoint of the interval
$[0,k|\mathring{A}|^2]$, we obtain
\[
-\frac{k}{2}|\mathring{A}|^2
\leq \lambda_i^2-\frac{k}{2}|\mathring{A}|^2
\leq \frac{k}{2}|\mathring{A}|^2,
\]
where $\lambda_i$ are the eigenvalues of $\mathring{A}$.
In particular, for every unit vector $e$,
\[
\left|
\left(\mathring{A}^2-\frac{k}{2}|\mathring{A}|^2 I\right)e
\right|
\leq\frac{k}{2}|\mathring{A}|^2.
\]
We therefore choose $\ell$ so that
\[
\frac1n+\frac{\ell}{\rho}=\frac k2.
\]
With this choice we have
\begin{equation}\label{eq:ell}
\ell=\rho\left(\frac k2-\frac1n\right),
\qquad
Y=\frac{\rho}{2}\left(
(n-2)H\mathring{A}
-\left(\mathring{A}^2-\frac{k}{2}|\mathring{A}|^2 I\right)
\right)e.
\end{equation}
Consequently,
\[
|Y|\leq\frac{\rho}{2}\left(
(n-2)H|\mathring{A}e|
+\frac{k}{2}|\mathring{A}|^2
\right).
\]

To estimate $|\operatorname{Ric}^{\circ}|$, we shall also
need the following algebraic inequality, which will be proved in the Appendix.
\begin{equation}\label{eq:fourth}
 \left|\AAo^2-\frac{\Anorm^2}{n}I\right|
 \le\frac{n-2}{\sqrt{n(n-1)}}\Anorm^2 .
\end{equation}

Using \(|\AAo e|\le\sqrt k\,\Anorm\) and recalling that
\(2k-1=(n-2)/n\), we obtain from \eqref{eq:ell}, \eqref{eq:fourth} and Gauss equation,
\begin{equation}\label{eq:tensor}
 |Y|\le\frac\rho2 r\left(\frac k2 r+(2k-1)h\right),
 \qquad |\RicO|\le\frac{2k-1}{\sqrt k}r(r+h).
\end{equation}

By \eqref{eq:tensor} we have
\[
\frac{a\rho^2}{4}|\operatorname{Ric}^{\circ}|^2
+\frac{a}{a-k}|Y|^2
\leq J(r,h),
\]
where
\[
J(r,h)=\frac{a\rho^2r^2}{4}
\left\{
\frac{(2k-1)^2}{k}(r+h)^2
+\frac{\big(kr/2+(2k-1)h\big)^2}{a-k}
\right\}.
\]
Combining this inequality with the estimate \eqref{eq:compl_square}, we obtain
\[
a|W|^2-|We-Y|^2
-\frac{a\rho^2}{4}|\operatorname{Ric}^{\circ}|^2
\geq -J(r,h).
\]
We are now in a position to obtain the desired lower bound
for the terms involving $D$ or the direction $e$.
Indeed, multiplying \eqref{eq:Hessian} by $u\eta^4$ and integrating over
$\Omega$, we observe that the integrals of the two terms
in the second line of \eqref{eq:Hessian} are error terms by \eqref{eq:bianchi}  and \eqref{eq:direction}.
Hence, for every $\varepsilon>0$, we obtain

\begin{equation}\label{eq:2.2}
\begin{aligned}
&\int_\Omega u\eta^4\left\{
a|D|^2
+a|\nabla\log u|^2\operatorname{Ric}^{\circ}(e,e)
-\left|De-\frac{\ell r^2}{2}e\right|^2
\right\}\\
&\qquad\geq
-\int_\Omega u\eta^4\left\{
k(a-k)\delta^2|\nabla\log u|^4
+k\delta\ell r^2|\nabla\log u|^2
+J(r,h)
\right\}\\
&\qquad\quad
-\varepsilon\mathcal E-C_\varepsilon\mathcal R.
\end{aligned}
\end{equation}

\subsection{The terms involving $|\mathring{A}|$ and $H$}\label{sec:scalar}

In this subsection, we first estimate the term $\big(\Anorm^4-nH^2\Anorm^2-nH\tr(\AAo^3)\big)$ in \eqref{eq:afterSimons}.  This allows us to obtain a quadratic polynomial in
$|\nabla\log u|^2$, whose leading coefficient is positive
for $n\leq 11$. Completing the square reduces the problem
to finding a suitable lower bound for a scalar function
of $|\mathring{A}|$ and $H$ only.
 Okumura's \text inequality \cite{Okumura} gives 
\[
 |\tr(\AAo^3)|\le\frac{n-2}{\sqrt{n(n-1)}}\,r^3 .
\]
Thus,
\[
 r^4-nH^2r^2-nH\tr(\AAo^3)
 \le r^4+\frac{n-2}{n-1}hr^3-\frac{h^2}{n-1}r^2
 =r^2(r+h)\left(r-\frac h{n-1}\right).
\]

Since $p\geq0$, we obtain
\[
-p\left(r^4-nH^2r^2-nH\operatorname{tr}(\mathring{A}^3)\right)
\geq -pr^2(r+h)\left(r-\frac{h}{n-1}\right).
\]

We now return to \eqref{eq:before_hessian}.
Using the preceding lower bound for the cubic term in
$\mathring{A}$ and the estimate obtained in \eqref{eq:2.2} for the integral of the last three terms,
we are left, up to error terms after integration, with
the following quadratic polynomial in $|\nabla\log u|^2$

\[
 \alpha\lognorm^4+\beta\lognorm^2
 +|A|^2F^2-pr^2(r+h)\left(r-\frac h{n-1}\right)-J(r,h),
\]
where
\begin{equation}\label{eq:alphabeta}
\begin{aligned}
 \alpha&=\frac a{n-1}-\frac14-k(a-k)\delta^2,\\
 \beta&=|A|^2+\frac an(h^2-r^2)-\frac{F^2}4
          -\left(k\delta\ell+\frac{\ell^2}{4c}\right)r^2.
\end{aligned}
\end{equation}
Notice that  the restriction on the dimension enters here. We have that, for \(n\le11\),
\[
 \alpha\ge\frac a{10}-\frac14-a\delta^2=\frac{23}{2500}>0.
\]
Notice that, for $n=12$, the above choice of
parameters yields $\alpha<0$, so that the following completion
of the square does not provide a lower bound.
As the polynomial is quadratic of degree 4 in \(\lognorm\), we can  complete the square. We obtain
\begin{equation}\label{eq:square}
 \weighted\left\{\alpha\left(\lognorm^2+\frac{\beta}{2\alpha}\right)^2
                  +\mathcal P(r,h)\right\}\le\errorbound ,
\end{equation}
where
\begin{equation}\label{eq:scalar}
 \mathcal P(r,h)=
 \left(r^2+\frac{h^2}{n-1}\right)F^2
 -pr^2(r+h)\left(r-\frac h{n-1}\right)-J(r,h)-\frac{\beta^2}{4\alpha}.
\end{equation}

\subsection{The conclusion of the proof and the choice of the multiplier}\label{sec:multiplier}

In view of \eqref{eq:square}, a lower bound of the form
\[
\mathcal P(r,h)\geq c_n(r^4+h^4),
\]
where \(c_n>0\) depends only on the dimension, would allow us to conclude the proof of the desired inequality. Indeed, since \(\alpha>0\) and \(|\beta|\leq C_n(r^2+h^2)\), we have
\[
\begin{aligned}
|\nabla\log u|^4
&\leq 2\left(|\nabla\log u|^2+\frac{\beta}{2\alpha}\right)^2
+\frac{\beta^2}{2\alpha^2}\\
&\leq 2\left(|\nabla\log u|^2+\frac{\beta}{2\alpha}\right)^2
+C_n(r^4+h^4).
\end{aligned}
\]
Thus, such a lower bound would allow us to control all three terms \(|\nabla\log u|^4\), \(|\mathring A|^4\) and \(H^4\) by the integrand in \eqref{eq:square} thus obtaining \eqref{eq:energyestimate2}.

It remains to choose the multiplier \(p\) so that the above lower bound holds. Recall that \(p\) must also satisfy \eqref{eq:pcondition}.
The following lemma shows that both conditions can be satisfied simultaneously for \(2\leq n\leq11\).

\begin{lemma}\label{lem:scalar}
For $2\leq n\leq 11$ and $h>0$ there exists a nonnegative
function $p$ satisfying the assumptions of
Lemma~\ref{lem:four}, with bounds independent of $h$,
such that, for every $r\geq0$,
\begin{equation}\label{eq:two}
\frac{n+2}{n}p+rp'\geq(F')^2,\qquad
\mathcal P(r,h)\geq c_n(r^4+h^4),
\end{equation}
where $c_n>0$ is a constant depending only on the dimension.
\end{lemma}

\begin{proof}
The idea of the proof is to introduce a change of variable
which removes the square root in the expression of $F$
and allows us to reduce both inequalities in
\eqref{eq:two} to the positivity of two polynomials.

\medskip
\noindent
\textit{Step 1. The change of variable and the choice of $p$.}

For $r>0$, we introduce the variable $v$ defined by
\[
\frac hr=v-\frac1v,\qquad v\geq1.
\]
Since
\[
\sqrt{1+\frac{h^2}{4r^2}}
=\frac12\left(v+\frac1v\right),
\]
we can write
\[
F(r)=\sqrt{c}\,r\,\frac{5v^2+1}{6v}.
\]
We choose $p$ to be the following rational function of $v$,
\begin{equation}\label{eq:multiplier}
\begin{aligned}
p(r)&=\frac{N(v)}{L(v)},\\
N(v)&=\frac{19}{8}+18(v-1),\\
L(v)&=1+\frac{17}{2}(v-1)+11(v-1)^2+5(v-1)^3.
\end{aligned}
\end{equation}
Notice that both $N(v)$ and $L(v)$ are positive for
$v\geq1$.

\medskip
\noindent
\textit{Step 2. Admissibility of the multiplier.}

We first verify that $p$ satisfies the assumptions of
Lemma~\ref{lem:four}.

Solving the equation $h/r=v-1/v$ for $v$, we obtain
\[
v=\frac{h+\sqrt{h^2+4r^2}}{2r},
\qquad
\frac1v=\frac{2r}{h+\sqrt{h^2+4r^2}}.
\]
In particular, $v\to\infty$ as $r\to0$, for fixed $h>0$.
Since $N$ and $L$ have degree one and three, respectively,
multiplying both numerator and denominator in
\eqref{eq:multiplier} by $v^{-3}$, we can write
\[
p(r)=r^2\psi(r),
\]
where $\psi$ is smooth near $r=0$.
Thus, setting $p(0)=0$, we obtain a $C^1$ function
of $r^2$. Indeed, for $r>0$,
\[
\frac{dp}{d(r^2)}
=\psi(r)+\frac r2\psi'(r),
\]
which converges to $\psi(0)$ as $r\to0$.

Differentiating $h/r=v-1/v$ with respect to $r$,
keeping $h$ fixed, we obtain
\[
-\frac{h}{r^2}
=\left(1+\frac1{v^2}\right)\frac{dv}{dr},
\]
and hence
\[
r\frac{dv}{dr}
=-\frac{v(v^2-1)}{v^2+1}.
\]
By the chain rule,
\[
rp'(r)
=-\frac{v(v^2-1)}{v^2+1}
\frac{N_vL-NL_v}{L^2},
\]
where $N_v$ and $L_v$ denote derivatives with respect to $v$.

Since $N/L=O(v^{-2})$ and $(N/L)'=O(v^{-3})$
as $v\to\infty$, both $p$ and $rp'$ are bounded on
$[0,\infty)$, independently of $h$.

\medskip
\noindent
\textit{Step 3. Reduction to two polynomial inequalities.}

We first consider the first inequality in \eqref{eq:two}.
Differentiating $F$ with respect to $r$, keeping $h$
fixed, we have
\[
(F')^2=\frac{cr^2}{r^2+h^2/4}
=\frac{4cv^2}{(v^2+1)^2}.
\]
Consequently, substituting the expressions of $p$, $rp'$
and $(F')^2$ the first inequality in \eqref{eq:two},  we obtain
\[
\frac{n+2}{n}p+rp'-(F')^2
=\frac{P_1(v)}{L^2(v^2+1)^2},
\]
where $P_1$ is a polynomial in $v$.
Since the denominator is positive, it suffices to prove
that $P_1(v)\geq0$ for every $v\geq1$.

We now consider the second inequality in \eqref{eq:two}.

Notice that $p$ depends only on the ratio $h/r$.
It follows from \eqref{eq:scalar} that $\mathcal P$
is homogeneous of degree four in $r$ and $h$.
Since
\[
(r,h)=\frac rv(v,v^2-1),
\]
we have
\[
\mathcal P(r,h)
=\left(\frac rv\right)^4\mathcal P(v,v^2-1)
\]
and
\[
r^4+h^4
=\left(\frac rv\right)^4
\left(v^4+(v^2-1)^4\right).
\]
Thus, it suffices to prove that
\begin{equation}\label{eq:1000}
\mathcal P(v,v^2-1)
\geq\frac{v^4+(v^2-1)^4}{1000}
\end{equation}
for every $v\geq1$.

At $(r,h)=(v,v^2-1)$ we have
\[
F^2=\frac{c}{36}(5v^2+1)^2.
\]
Therefore, the only denominator depending on $v$
in the expression of $\mathcal P(v,v^2-1)$
comes from the multiplier $p=N/L$.
Multiplying  inequality \eqref{eq:1000} by $L(v)>0$,
we obtain a second polynomial inequality.

We have thus reduced the proof of \eqref{eq:two}
to showing that the two polynomials
\begin{equation}\label{eq:polynomials}
\begin{aligned}
P_1(v)
&=\frac{n+2}{n}NL(v^2+1)^2\\
&\quad+v(v^4-1)(NL'-N'L)-4cv^2L^2,\\
P_2(v)
&=L\left(\mathcal P(v,v^2-1)
-\frac{v^4+(v^2-1)^4}{1000}\right)
\end{aligned}
\end{equation}
are nonnegative for every $v\geq1$.

\medskip
\noindent
\textit{Step 4. Positivity of the polynomials.}

Since $v\geq1$, it is convenient to expand both
polynomials in powers of $v-1$.
For each of them we write
\[
P_i(v)=\sum_{j=0}^d b_j(v-1)^j,
\qquad
b_j=\frac{P_i^{(j)}(1)}{j!},
\]
where $d=8$ for $P_1$ and $d=11$ for $P_2$.

Direct computation of the coefficients in
\eqref{eq:polynomials} shows that, for $2\leq n\leq10$,
all the coefficients of both polynomials are positive.
Hence both polynomials are positive for every $v\geq1$.

It remains to consider the case $n=11$.
In this case, for both polynomials, the only negative
coefficient is $b_1$. Thus, since $v\geq1$,
\[
\sum_{j=3}^d b_j(v-1)^j\geq0,
\]
and it suffices to show that
\[
b_0+b_1(v-1)+b_2(v-1)^2>0
\]
and, since $b_2>0$, it is enough to verify that the discriminant
is negative.

A direct computation gives
\[
P_1^{(1)}(1)^2-2P_1(1)P_1^{(2)}(1)
=-\frac{3959}{12100}<0.
\]
Similarly, for the second polynomial, we have
\[
P_2(1)>\frac{33}{10000},\qquad
|P_2^{(1)}(1)|<\frac{11}{100},\qquad
P_2^{(2)}(1)>8,
\]
which yields
\[
P_2'(1)^2-2P_2(1)P_2''(1)
<\left(\frac{11}{100}\right)^2
-16\frac{33}{10000}
=-\frac{407}{10000}<0.
\]
Consequently, both polynomials are strictly positive
for every $v\geq1$. This proves \eqref{eq:two} for $r>0$
and, by continuity, also for $r=0$.

\end{proof}

\section{Proof of Theorem~\ref{thm:main}}\label{sec:proof-main}

Suppose by contradiction that $H\ne0$ and choose the orientation so that
$H>0$. Since $M$ has finite index, it is stable outside a compact set $K$.
Choose $\psi$ as in Theorem~\ref{thm:resolvent}.
Consider $\Omega= M \setminus (K \cup \operatorname{supp}(\psi))$ and let $0 \le \chi \le 1$ with $\chi=0$ near $K \cup \operatorname{supp}(\psi)$ and $\chi=1$ outside of a compact $K_0$.

Define a cutoff function $0 \le \theta_R \le 1$ that is $\theta_R=1$ on $B_R(p)$, $\theta_R=0$ outside of $B_{2R}(p)$ and $|\nabla \theta_R| \le 2/R$. 

Since $\Delta u_\lambda=\lambda u_\lambda$ in $\Omega$, we may apply
Theorem~\ref{thm:disuguaglianza_fondamentale} with $\eta=\chi\theta_R$
and $u=u_\lambda$ given by Theorem~\ref{thm:resolvent}. We obtain
\begin{equation}
\label{eq:caccioppolievaluated}
\int_Mu_\lambda\chi^4\theta_R^4
\left(|\nabla\log u_\lambda|^4+H^4\right)
\leq C_n\int_Mu_\lambda
|\nabla(\chi\theta_R)|^4
+C_n\lambda^2
\int_Mu_\lambda\chi^4\theta_R^4.
\end{equation}

 We now estimate the right hand side of \eqref{eq:caccioppolievaluated}. 

Since \(0\leq\chi,\theta_R\leq1\), by \eqref{eq:constrainu} the last term on the right hand side satisfies
\[
C_n\lambda^2\int_Mu_\lambda\chi^4\theta_R^4
\leq C_n\lambda^2\int_Mu_\lambda
\leq C_n\lambda^2.
\]
Note that
\begin{equation}\label{eq:term1}
|\nabla (\chi \theta_R)|^4 \le 8 \left( \theta_R^4 |\nabla \chi|^4 + \chi ^4 |\nabla \theta_R|^4\right) \le 8(|\nabla \chi |^4 + |\nabla \theta_R|^4).
\end{equation}
Moreover,
\begin{equation}\label{eq:term2}
    \int_\Omega u_\lambda |\nabla \chi |^4 \le ||\nabla \chi ||_\infty^4 \int_{K_0} u_\lambda.
\end{equation}

Then, using  \eqref{eq:term1} and \eqref{eq:term2} one gets
\begin{equation}
\label{eq:rhs}
    C_n\int_Mu_\lambda
|\nabla(\chi\theta_R)|^4
+C_n\lambda^2
\int_Mu_\lambda\chi^4\theta_R^4 \le C_\chi \int_{K_0} u_\lambda + \frac{C}{R^4} +C_n \lambda^2,
\end{equation}
where $C_\chi=8C_n ||\nabla \chi||^4_\infty$ and $C= 128 C_n$.

Fix $\lambda>0$ and let $R\to\infty$.
Since $\theta_R=1$ on $B_R(p)$, we have
$\theta_R(x)\to 1$ for every $x\in M$.
The integrands on the left-hand side of
\eqref{eq:caccioppolievaluated} are nonnegative.
Thus, by Fatou's lemma, \eqref{eq:caccioppolievaluated}
and \eqref{eq:rhs}, we obtain
\[
\begin{aligned}
&\int_M u_\lambda\chi^4
\left(|\nabla\log u_\lambda|^4+H^4\right)\\
&\quad\leq \liminf_{R\to\infty}
\int_M u_\lambda\chi^4\theta_R^4
\left(|\nabla\log u_\lambda|^4+H^4\right)\\
&\quad\leq C_\chi\int_{K_0}u_\lambda+C_n\lambda^2.
\end{aligned}
\]
Since $\chi=1$ on $M\setminus K_0$, restricting
the integral to this set gives
\[
\begin{aligned}
&\int_{M\setminus K_0}u_\lambda
|\nabla\log u_\lambda|^4
+H^4\int_{M\setminus K_0}u_\lambda\\
&\quad\leq C_\chi\int_{K_0}u_\lambda+C_n\lambda^2\\
&\quad\leq C_\chi+C_n\lambda^2,
\end{aligned}
\]
where the last inequality follows from
\eqref{eq:constrainu}.

In particular,
\begin{equation}
\label{eq:exterior-gradient}
\int_{M\setminus K_0}u_\lambda
|\nabla\log u_\lambda|^4<\infty.
\end{equation}

Write $ |\nabla u_\lambda|=u_\lambda^{3/4}u_\lambda^{1/4}|\nabla \log u_\lambda |$ and 
applying H\"older inequality with exponents $4/3$ and $4$
\begin{equation}
    \int_{M \setminus K_0} |\nabla u_\lambda| \le \left( \int_{M \setminus K_0} u_\lambda \right)^ {\frac{3}{4}}\left( \int_{M \setminus K_0} u_\lambda |\nabla \log u_\lambda |^4\right)^ {\frac{1}{4}} < \infty
\end{equation}
Since $u_\lambda$ is smooth and $K_0$ is compact, it follows that
$|\nabla u_\lambda|\in L^1(M)$. Moreover,
$\Delta u_\lambda=\lambda(u_\lambda-\psi)\in L^1(M)$ by
\eqref{eq:risolvente} and \eqref{eq:constrainu}. Integration by parts gives
\[
\left|\int_M\theta_R\Delta u_\lambda\right|
=\left|\int_M\langle\nabla\theta_R,\nabla u_\lambda\rangle\right|
\leq \frac{2}{R}\int_M|\nabla u_\lambda|\longrightarrow 0.
\]
By dominated convergence, $\int_M\Delta u_\lambda=0$.
Integrating \eqref{eq:risolvente} and using $\int_M\psi=1$ and
$\lambda>0$, we conclude that
\begin{equation}
\label{eq:integrale=1}
\int_M u_\lambda=1.
\end{equation}
Finally,
\begin{equation}
\begin{split}
    H^4 &= H^4 \int_M u_\lambda = H^4 \left( \int_{K_0} u_\lambda + \int_{M \setminus K_0} u _\lambda\right) \\
    &\le (H^4 + C_ \chi ) \int_{K_0} u_\lambda + C_n \lambda^2.
    \end{split}
\end{equation}
 
 Letting $\lambda \to 0$, then   $\int_{K_0} u_\lambda\longrightarrow 0$  and the previous inequality gives $H=0.$

This concludes the proof.

\appendix
\setcounter{equation}{0}
\renewcommand{\theequation}{\thesection.\arabic{equation}}
\renewcommand{\theHequation}{appendix.\thesection.\arabic{equation}}
\section{Proof of Lemma~\ref{lem:four} and inequality \eqref{eq:fourth} }\label{app:proof}

We use the notation and the estimates of Section~\ref{sec:fundamental}.
We prove \eqref{eq:direction} first, since it is needed in the proof
of \eqref{eq:bochner}.

\subsection{Hessian term. Proof of (\ref{eq:direction})}

We apply \eqref{eq:drift} with \(G=\lognorm^2\le Z\). By \eqref{eq:D},
\[
 \inner{\gradlog}{\nabla\lognorm^2}=-2\lognorm^2D(e,e).
\]
Thus
\[
 \left|\weighted\lognorm^2D(e,e)\right|
 =\frac12\left|\weighted\inner{\gradlog}{\nabla\lognorm^2}\right|
 \le\errorbound ,
\]
which proves \eqref{eq:direction}.

\subsection{Bochner's formula. Proof of (\ref{eq:bochner})}

By the definition of \(D\),
\[
 |\nabla^2\log u|^2
 =|D|^2-\frac{2(\lognorm^2-\lambda)}{n-1}D(e,e)
          +\frac{(\lognorm^2-\lambda)^2}{n-1}.
\]
Indeed, \(\inner{D}{I-P_e}=\tr D-D(e,e)=-D(e,e)\), and
\(|I-P_e|^2=\tr(I-P_e)=n-1\).
Using \(\Delta\log u=\lambda-\lognorm^2\) in Bochner's formula gives
\begin{align*}
 \frac1{2u}\diver\big(u\nabla\lognorm^2\big)
 &=|\nabla^2\log u|^2
 -\frac12\inner{\gradlog}{\nabla\lognorm^2}+\lognorm^2\Ric(e,e)\\
 &=|D|^2+\frac{\lognorm^4}{n-1}+\lognorm^2\Ric(e,e)\\
 &\quad+\frac{n-3}{n-1}\lognorm^2D(e,e)
 +\frac{\lambda}{n-1}\big(2D(e,e)-2\lognorm^2+\lambda\big).
\end{align*}
Multiply by \(u\eta^4\) and integrate. The left hand side is controlled
by \eqref{eq:div} since
\(\big|\nabla\lognorm^2\big|\le2\lognorm|D|\le2Z^{3/2}\).
The last line is estimated by \eqref{eq:direction} and \eqref{eq:young}.
This proves \eqref{eq:bochner}.

\subsection{The contracted Bianchi identity. Proof of (\ref{eq:bianchi})}

Taking the trace in Gauss equation, we have
\(\operatorname{Scal}=n(n-1)H^2-\Anorm^2\). Since \(H\) is constant,
the contracted Bianchi identity gives
\[
 \diver \RicO=\left(\frac12-\frac1n\right)\nabla\operatorname{Scal}
         =-\frac{n-2}{2n}\nabla\Anorm^2 .
\]
Since \(\RicO\) is traceless, we have
\(\inner{\RicO}{I-P_e}=\tr\RicO-\RicO(e,e)=-\RicO(e,e)\).\\
Consequently,
\begin{align*}
 -\frac1u\diver(u\RicO\gradlog)
 &=-\inner{\RicO}{\nabla^2\log u}-\lognorm^2\RicO(e,e)
       -\inner{\diver \RicO}{\gradlog}\\
 &=\inner{\RicO}{D}-\frac n{n-1}\lognorm^2\RicO(e,e)
       +\frac{\lambda}{n-1}\RicO(e,e)\\
 &\quad+\frac{n-2}{2n}\inner{\gradlog}{\nabla\Anorm^2}.
\end{align*}
Here \(|\RicO|\le C(\Anorm^2+H^2)\le CZ\). Thus \eqref{eq:div} applies
to \(Y=-\RicO\gradlog\), and \eqref{eq:young} controls the term with
\(\lambda\). Applying \eqref{eq:drift} to \(G=\Anorm^2\) proves
\eqref{eq:bianchi}.

\subsection{Simons' formula. Proof of (\ref{eq:simons})}

For a Euclidean hypersurface of constant mean curvature, commuting
covariant derivatives in the Codazzi equation gives
\(\Delta A=nHA^2-|A|^2A\). Taking the inner product with \(\AAo\) and
using \(\inner{A^2}{\AAo}=\tr(\AAo^3)+2H\Anorm^2\), we have
\[
 \frac12\Delta\Anorm^2
 =|\nabla\AAo|^2-\Anorm^4+nH^2\Anorm^2+nH\tr(\AAo^3).
\]
To integrate this identity with the multiplier \(p\), put
\[
 G=\int_0^{\Anorm}y p(y)\,dy
 =\frac12\int_0^{\Anorm^2}p(\sqrt t)\,dt .
\]
The second expression shows that \(G\) is \(C^2\), also at the umbilic
points. We have
\[
 \nabla G=\frac p2\nabla\Anorm^2,\qquad
 \Delta G=\frac p2\Delta\Anorm^2+\Anorm p'\gradAnorm^2
 \quad\text{almost everywhere}.
\]
Thus the integral in \eqref{eq:simons} is precisely \(\weighted\Delta G\).
Since
\[
 u\Delta G=\diver\big(u\nabla G-G\nabla u\big)+\lambda uG,
\]
this integral equals
\[
 -4\int_\Omega u\eta^3
 \inner{\nabla G-G\gradlog}{\nabla\eta}+\lambda\weighted G.
\]
Now \(|G|\le\|p\|_\infty\Anorm^2/2\) and
\(|\nabla G|\le\|p\|_\infty\Anorm|\nabla\AAo|\).
The first term is therefore bounded by a constant times
\(\int_\Omega u\eta^3|\nabla\eta|Z^{3/2}\), and the second by a constant
times \(\lambda\weighted Z\). This proves \eqref{eq:simons} by
\eqref{eq:young} and completes the proof of Lemma~\ref{lem:four}.\hfill\(\square\)

\subsection{Proof of (\ref{eq:fourth})}

Recall that \eqref{eq:fourth} reads
\[
 \left|\AAo^2-\frac{\Anorm^2}{n}I\right|
 \leq\frac{n-2}{\sqrt{n(n-1)}}\Anorm^2 .
\]

By homogeneity, we may assume that $|\mathring{A}|=1$.
Let $\xi_1,\ldots,\xi_n$ be the eigenvalues of
$\mathring{A}$. It suffices to maximize
$\sum_{i=1}^n\xi_i^4$ subject to the constraints
\[
\sum_{i=1}^n\xi_i=0,\qquad
\sum_{i=1}^n\xi_i^2=1.
\]
At a maximum, the eigenvalues satisfy a common equation
$\xi^3-b\xi-c=0$ by the Lagrange multiplier rule. Multiplying by $\xi_i$, summing over $i$ and using
the two constraints, we obtain
\[
b=\sum_{i=1}^n\xi_i^4.
\]
Since the eigenvalues are roots of a cubic polynomial,
there are at most three distinct eigenvalues.
Moreover, since $\mathring{A}$ is traceless, if all the
eigenvalues were equal, they would necessarily vanish,
contradicting the assumption $|\mathring{A}|=1$.
Thus, there are either two or three distinct eigenvalues.
If there are three distinct eigenvalues, say $\alpha$,
$\beta$ and $\gamma$,  we have
\[
\alpha+\beta+\gamma=0,\qquad
\alpha\beta+\alpha\gamma+\beta\gamma=-b.
\]
Consequently,
\[
2b=\alpha^2+\beta^2+\gamma^2
\leq\sum_{i=1}^n\xi_i^2=1,
\] 
where the inequality follows from the fact that each
of the three eigenvalues occurs with multiplicity at
least one.

If there are two distinct eigenvalues, say $\alpha$
and $\beta$, with multiplicities $j$ and $n-j$,
respectively, the two constraints give
\[
j\alpha+(n-j)\beta=0,\qquad
j\alpha^2+(n-j)\beta^2=1.
\]
It follows that
\[
\alpha^2=\frac{n-j}{nj},\qquad
\beta^2=\frac{j}{n(n-j)}.
\]
Hence,
\begin{align*}
b&=j\alpha^4+(n-j)\beta^4\\
&=\frac{(n-j)^3+j^3}{n^2j(n-j)}\\
&=\frac{n}{j(n-j)}-\frac3n
\leq\frac{n}{n-1}-\frac3n,
\end{align*}
where the last inequality follows from
$j(n-j)\geq n-1$ for $1\leq j\leq n-1$.
Since
\[
\frac{n}{n-1}-\frac3n-\frac12
=\frac{(n-2)(n-3)}{2n(n-1)}\geq0
\]
for $n\geq3$, and only the second case occurs
when $n=2$, we conclude that, in all dimensions,
\[
b\leq\frac{n}{n-1}-\frac3n.
\]
Therefore, recalling that $|\mathring{A}|=1$, we obtain
\begin{align*}
\left|\mathring{A}^2-\frac1n I\right|^2
&=\sum_{i=1}^n\left(\xi_i^2-\frac1n\right)^2\\
&=\sum_{i=1}^n\xi_i^4-\frac1n\\
&\leq\frac{n}{n-1}-\frac4n
=\frac{(n-2)^2}{n(n-1)}.
\end{align*}
Taking square roots and using homogeneity proves \eqref{eq:fourth}.

\

{\bf Acknowledgments.} The authors were partially supported by PRIN-2022AP8HZ9 and  INdAM-GNSAGA.

\

{\bf AI Disclosure.} The AI was used in the preparation  of this article.

{Barbara Nelli}

 {ORCID: 0000-0002-0879-8390}

{DISIM - Universit\`{a} dell'Aquila}
    
    {barbara.nelli@univaq.it}

    \
    
{Claudia Pontuale }

{DISIM - Universit\`{a} dell'Aquila}
    
    {claudia.pontuale@graduate.univaq.it}

\end{document}